\documentclass[11pt,a4paper]{amsart}
\usepackage[T1]{fontenc}
\usepackage[utf8]{inputenc}
\usepackage{amsmath,amssymb,amsthm,mathrsfs}
\usepackage[margin=31mm]{geometry}
\usepackage{microtype}
\usepackage[hidelinks]{hyperref}
\newtheorem{theorem}{Theorem}
\newtheorem{lemma}[theorem]{Lemma}
\newtheorem{corollary}[theorem]{Corollary}
\newcommand{\K}{\mathbb K}
\newcommand{\W}{\mathcal W}
\newcommand{\B}{\mathcal B}
\newcommand{\D}{\Delta}
\newcommand{\M}{\mathcal M}
\newcommand{\wn}[1]{\lVert #1\rVert_{w}}
\newcommand{\norm}[1]{\lVert #1\rVert}

\title[Duality of the weak essential norm]{Duality of the weak essential norm on spaces of continuous functions}
\author[N. Caro-Montoya]{Nicol\'as Caro-Montoya}
\address{Departamento de Matem\'atica, Centro de Ci\^encias Exatas e da Natureza, Universidade Federal de Pernambuco, Recife, PE, 50740-560, Brazil}
\email{jorge.caro@ufpe.br}
\author[L. M. Casta\~no-Mar\'in]{Luis Miguel Casta\~no-Mar\'in}
\address{Departamento de Matem\'aticas, Universidad Nacional de Colombia, Bogot\'a, Colombia}
\email{lucastanom@unal.edu.co}
\author[D. N\'u\~nez-Alarc\'on]{Daniel N\'u\~nez-Alarc\'on}
\address{Departamento de Matem\'aticas, Universidad Nacional de Colombia, Bogot\'a, 111321, Colombia}
\email{dnuneza@unal.edu.co}
\begin{document}
\begin{abstract}
For every bounded operator $T:C(K)\to C(L)$, where $K$ is compact metrizable and $L$ is compact Hausdorff, we prove that $\wn{T^*}\leq\wn{T}\leq2\wn{T^*}$. The factor $2$ is optimal for every such pair with $K$ infinite and $L$ containing a nontrivial convergent sequence. This answers a question of Acuaviva and Nasseri on the duality of the weak essential norm and a question of Tylli on its minimality. In fact, on the weak Calkin algebra of every infinite compact metrizable space the weak essential norm is minimal but does not have Bonsall's minimality property.
\end{abstract}
\maketitle

\section{Introduction}
For Banach spaces $E$ and $F$ over $\K=\mathbb R$ or $\mathbb C$, let $\B(E,F)$ denote the space of bounded linear operators from $E$ to $F$. An operator $T\in\B(E,F)$ is weakly compact if $T(B_E)$ is relatively weakly compact, where $B_E$ denotes the closed unit ball of $E$. The weak essential norm of $T$ is
\[
\wn{T}=\inf\{\norm{T-W}: W\in\W(E,F)\},
\]
where $\W(E,F)$ is the closed operator ideal of weakly compact operators. We write $\B(E)=\B(E,E)$ and $\W(E)=\W(E,E)$.

The relation between the essential norm of an operator and that of its adjoint was studied by Axler, Jewell and Shields \cite{AJS}. For the weak essential norm, Gantmacher's theorem gives $T\in\W(E,F)$ if and only if $T^*\in\W(F^*,E^*)$. In particular,
\[
\wn{T^*}\leq\wn{T}\qquad(T\in\B(E,F)).
\]
Tylli \cite{TylliDuality} showed that the reverse inequality, up to a multiplicative constant, cannot hold with a constant independent of the spaces and the operator.

For operators between $AL$-spaces, Acuaviva and Nasseri \cite{AN} extended Weis's theorem \cite{Weis} on best weakly compact approximation in $L_1[0,1]$. Fakhoury had earlier studied weakly compact approximation for operators from $L_1(\mu)$ into $C(K)$-spaces \cite{Fakhoury}. In their study of operators between $C(K)$-spaces, Acuaviva and Nasseri \cite[Question 1.10]{AN} asked whether there is a constant $c>0$ such that
\begin{equation}\label{question}
\wn{T^*}\geq c\wn{T}\qquad(T\in\B(C[0,1])).
\end{equation}
We prove that the largest such $c$ is $1/2$. More generally, the estimate holds for operators from $C(K)$ to $C(L)$ whenever $K$ is compact metrizable and $L$ is compact Hausdorff. If $L$ is extremally disconnected, the two norms coincide for arbitrary compact Hausdorff $K$, by \cite[Corollary 1.2]{AN}. For operators on the Rademacher quotient of $L_1[0,1]$, Nasseri \cite[Theorem B]{Nasseri} obtained a factor-$2$ estimate of the weak essential norm in terms of the norm of the induced operator on the bidual quotient.

For a compact Hausdorff space $K$, we identify $C(K)^*$ with the space $\M(K)$ of finite regular Borel measures, with norm $\norm{\mu}=|\mu|(K)$. We use the supremum norm on $C(K)$.

\begin{theorem}\label{main}
Let $K$ be a compact metrizable space and let $L$ be a compact Hausdorff space. For every $T\in\B(C(K),C(L))$,
\begin{equation}\label{mainineq}
\wn{T^*}\leq\wn{T}\leq 2\wn{T^*}.
\end{equation}
If $K$ is infinite and $L$ contains a nontrivial convergent sequence, there is an operator $T$ for which $\wn{T}=2$ and $\wn{T^*}=1$. Both assertions hold over the real and complex scalar fields.
\end{theorem}

A consequence of Theorem~\ref{main} is an affirmative answer to a question of Tylli \cite[Problems]{TylliExotic} concerning the minimality of the norm on the weak Calkin algebra of $C[0,1]$ (see also Gonz\'alez, Saksman and Tylli \cite{GST} on representations of weak Calkin algebras).

An algebra norm $p$ on an algebra $\mathcal A$ is minimal if every algebra norm $q$ on $\mathcal A$ admits a constant $C>0$ such that $p(a)\leq Cq(a)$ for every $a\in\mathcal A$. It has Bonsall's minimality property if every algebra norm $q\leq p$ is equal to $p$. For the ordinary Calkin algebra, Acuaviva \cite{Acuaviva} proved minimality of the essential norm on $C_0(K)$ for scattered locally compact Hausdorff $K$. By \cite[Corollaries 1.9 and 1.13]{AN}, the norm induced by $T\mapsto\wn{T^*}$ on the weak Calkin algebra of $C(K)$ is minimal and has Bonsall's minimality property whenever $K$ is sequentially compact and compact Hausdorff. Theorem~\ref{main} thus yields the following consequence.

\begin{corollary}\label{calkin}
For every infinite compact metrizable space $K$, the weak essential norm on $\B(C(K))/\W(C(K))$ is minimal, but does not have Bonsall's minimality property. In particular, this answers Tylli's question for $C[0,1]$.
\end{corollary}

A weakly compact operator $A:\M(L)\to\M(K)$ approximating $T^*$ need not be an adjoint. The measures $A\delta_t$, where $\delta_t$ is the Dirac measure at $t$, give estimates for the variation of $T^*\delta_t$ on sets of small measure. Lemma~\ref{truncation} then gives a weak-star continuous approximation by measures with uniformly bounded densities.

\section{Approximation of families of measures}

Let $\D=\{0,1\}^{\mathbb N}$ be the Cantor space. The approximation below uses a binary clopen filtration with a uniform lower bound on the relative measure of each child.

\begin{lemma}\label{balanced}
Let $\lambda$ be a nonatomic regular Borel probability measure of full support on $\D$. There is a sequence $(\mathcal P_n)_{n\geq0}$ of finite clopen partitions of $\D$, starting with $\mathcal P_0=\{\D\}$, such that every $E\in\mathcal P_n$ is the disjoint union of two cells $E_0,E_1\in\mathcal P_{n+1}$ satisfying
\begin{equation}\label{balance}
\tfrac14\lambda(E)\leq\lambda(E_i)\leq\tfrac34\lambda(E)\qquad (i=0,1).
\end{equation}
Moreover, every clopen subset of $\D$ is a union of cells of some $\mathcal P_n$.
\end{lemma}

\begin{proof}
By nonatomicity and regularity, every clopen set admits a finite clopen partition into sets of arbitrarily small measure: cover it by clopen neighborhoods of small measure and disjointify a finite subcover.

Fix clopen sets $E,F$. We refine $E$ by balanced binary splits until each cell lies in $F$ or its complement. If $A=E\cap F$ and $B=E\setminus F$ are both nonempty and of measure at least $\lambda(E)/4$, the split into $A,B$ suffices. Otherwise, interchanging $A$ and $B$ if necessary, assume $0<\lambda(A)<\lambda(E)/4$; if one is empty there is nothing to prove. Partition $B$ into clopen sets of measure less than $\lambda(E)/6$ and group them until their total measure first reaches $\lambda(E)/3$. Their union $H$ satisfies
\[
\tfrac13\lambda(E)\leq\lambda(H)<\tfrac12\lambda(E).
\]
The split into $H$ and $E\setminus H$ is balanced, and only the latter cell may need further refinement. Its measure is between $\lambda(E)/2$ and $2\lambda(E)/3$. If $A$ now has at least one quarter of its measure, we may split off $A$ (which still has less than one half of that measure). Otherwise repeat. The measure of the cell containing $A$ decreases by a factor at most $2/3$ at each such step, whereas $\lambda(A)>0$ is fixed. Hence the procedure terminates.

Enumerate a countable clopen base $(F_j)_{j\geq1}$ of $\D$. At stage $j$, refine each current cell by the preceding procedure for $F_j$. Extend the resulting finite binary trees to a common depth, using additional balanced splits as needed; these exist by the same grouping argument applied to a partition of a cell into small clopen sets. All nonempty cells have positive measure by full support. The resulting filtration refines every $F_j$ and hence every clopen set, by compactness.
\end{proof}

\begin{lemma}\label{truncation}
Let $L$ be compact Hausdorff and let $\lambda$ be a nonatomic regular Borel probability measure of full support on $\D$. Let $(\mu_t)_{t\in L}$ be a bounded weak-star continuous family in $\M(\D)$ and suppose that, for some $a\geq0$ and $\eta>0$,
\begin{equation}\label{smallsets}
\sup_{t\in L}|\mu_t|(B)\leq a
\qquad\text{whenever $B\subset\D$ is Borel and $\lambda(B)<\eta$.}
\end{equation}
There is a weak-star continuous family $(\rho_t)_{t\in L}$ in $\M(\D)$ with uniformly bounded densities with respect to $\lambda$ such that
\begin{equation}\label{familyerror}
\sup_{t\in L}\norm{\mu_t-\rho_t}\leq2a.
\end{equation}
\end{lemma}

\begin{proof}
Assume $L\ne\varnothing$. Put $b=\sup_t\norm{\mu_t}$ and choose $R>b$ with $4b/R<\eta$. Let $(\mathcal P_n)$ be as in Lemma~\ref{balanced}. For fixed $t\in L$ and $r\in[R,2R]$, construct partitions $\mathcal Q_n(t,r)$ starting with $\{\D\}$. At stage $n+1$, split each cell $E$ of $\mathcal Q_n(t,r)$ not previously stopped into its two children $E_0,E_1$ in $\mathcal P_{n+1}$ if
\begin{equation}\label{test}
 |\mu_t(E_i)|\leq r\lambda(E_i)\qquad(i=0,1).
\end{equation}
If the test fails, stop at $E$ and retain it at every subsequent stage. Thus the unstopped cells at stage $n$ belong to $\mathcal P_n$. Set
\begin{equation}\label{finite}
 d\rho_{t,r}^{(n)}=\sum_{E\in\mathcal Q_n(t,r)}
 \frac{\mu_t(E)}{\lambda(E)}\mathbf 1_E\,d\lambda.
\end{equation}
Since $|\mu_t(\D)|\leq b<r$, the splitting rule gives $|\mu_t(E)|\leq r\lambda(E)$ on every cell of $\mathcal Q_n(t,r)$. In particular,
\begin{equation}\label{density}
 \left|d\rho_{t,r}^{(n)}/d\lambda\right|\leq r.
\end{equation}

Let $B_n(t,r)$ be the union of the stopped cells at stage $n$. Each stopped cell $E$ has a child $E_i$ for which \eqref{test} fails. By \eqref{balance},
\[
\lambda(E)\leq4\lambda(E_i)<\frac4r|\mu_t(E_i)|
\leq\frac4r|\mu_t|(E).
\]
The stopped cells being disjoint, we have
\begin{equation}\label{smallstop}
\lambda(B_n(t,r))\leq\frac4r|\mu_t|(B_n(t,r))
\leq\frac{4b}{R}<\eta.
\end{equation}
It follows from \eqref{smallsets} that $|\mu_t|(B_n(t,r))\leq a$.

Let $V_n$ consist of the functions constant on the cells of $\mathcal P_n$. For $f\in V_n$, the integrals of $f$ with respect to $\mu_t$ and $\rho_{t,r}^{(n)}$ agree on every unstopped cell. On a stopped cell $E$ their difference is bounded in modulus by
\[
\norm{f}_\infty\bigl(|\mu_t|(E)+|\mu_t(E)|\bigr)
\leq2\norm{f}_\infty|\mu_t|(E).
\]
Summing over the stopped cells gives
\begin{equation}\label{finiteerr}
\left|\int_\D f\,d(\mu_t-\rho_{t,r}^{(n)})\right|
\leq2a\norm{f}_\infty\qquad(f\in V_n).
\end{equation}

A split preserves the mass of the parent cell. Since all cells split after stage $n$ lie inside cells of $\mathcal P_n$, and the densities on retained cells are unchanged, it follows that
\begin{equation}\label{consistent}
\int_\D f\,d\rho_{t,r}^{(m)}=\int_\D f\,d\rho_{t,r}^{(n)}
\qquad(f\in V_n,\ m\geq n).
\end{equation}
On $V=\bigcup_n V_n$ define the linear functional
\begin{equation}\label{average}
\Phi_t(f)=\frac1R\int_R^{2R}\int_\D f\,d\rho_{t,r}^{(n)}\,dr,
\qquad f\in V_n.
\end{equation}
This is well defined by \eqref{consistent}; for fixed $t,n$ the integrand is piecewise constant in $r$, with possible jumps only at the finitely many ratios $|\mu_t(E)|/\lambda(E)$ for $E\in\bigcup_{j=1}^n\mathcal P_j$. By \eqref{density},
\begin{equation}\label{L1bound}
|\Phi_t(f)|\leq 2R\norm{f}_{L_1(\lambda)}.
\end{equation}
Lemma~\ref{balanced} implies that $V$ is uniformly dense in $C(\D)$, and hence dense in $L_1(\lambda)$. Thus $\Phi_t$ extends to a functional on $L_1(\lambda)$ represented by some $g_t\in L_\infty(\lambda)$ with $\norm{g_t}_\infty\leq2R$. Put $\rho_t=g_t\lambda$. Averaging \eqref{finiteerr} and using uniform density gives $\norm{\mu_t-\rho_t}\leq2a$.

It remains to show that $t\mapsto\rho_t$ is weak-star continuous. Fix $f\in V_n$ and $t_0\in L$, and write $\mathcal E_n=\bigcup_{j=1}^n\mathcal P_j$ and $q_E(t)=|\mu_t(E)|/\lambda(E)$. Let $D(t,t_0)$ be the union of the intervals with endpoints $q_E(t),q_E(t_0)$, $E\in\mathcal E_n$, intersected with $[R,2R]$. Then
\[
 |D(t,t_0)|\leq\sum_{E\in\mathcal E_n}|q_E(t)-q_E(t_0)|.
\]
For $r\notin D(t,t_0)$ all the splitting decisions through stage $n$ agree for $t$ and $t_0$. Formula \eqref{finite} therefore gives
\[
\left|\int f\,d(\rho_{t,r}^{(n)}-\rho_{t_0,r}^{(n)})\right|
\leq\norm{f}_\infty\sum_{E\in\mathcal E_n\cup\{\D\}}
|\mu_t(E)-\mu_{t_0}(E)|.
\]
On $D(t,t_0)$ the left-hand side is at most $4R\norm{f}_\infty$, by \eqref{density}. Integrating these estimates in \eqref{average} yields
\begin{align*}
|\Phi_t(f)-\Phi_{t_0}(f)|\leq\norm{f}_\infty\bigg(&\sum_{E\in\mathcal E_n\cup\{\D\}}|\mu_t(E)-\mu_{t_0}(E)|\\
 &+4\sum_{E\in\mathcal E_n}|q_E(t)-q_E(t_0)|\bigg).
\end{align*}
All the cells are clopen, so weak-star continuity of $(\mu_t)$ makes the right-hand side tend to zero as $t\to t_0$. This proves continuity on $V$; since $\sup_t\norm{\rho_t}\leq2R$, uniform density gives continuity against every $f\in C(\D)$.
\end{proof}

\section{Proof of Theorem~\ref{main}}

By Milutin's averaging lemma (see \cite{Ditor}), every nonempty compact metrizable space $K$ is the image of the Cantor space under a continuous surjection admitting a regular averaging operator. In particular, there are contractions
\[
 J:C(K)\longrightarrow C(\D),\qquad P:C(\D)\longrightarrow C(K)
\]
such that $PJ=I_{C(K)}$. Weakly compact subsets of $L_1(\lambda)$ are uniformly integrable, by the Dunford--Pettis criterion (see \cite{DU}).

\begin{lemma}\label{control}
If $H\subset\M(\D)$ is weakly compact, there is a regular Borel probability measure $\lambda_0$ of full support on $\D$ such that all $\nu\in H$ are absolutely continuous with respect to $\lambda_0$ and
\begin{equation}\label{uniformac}
\lim_{\eta\downarrow0}\sup\{|\nu|(B):\nu\in H,\ B\text{ Borel},\ \lambda_0(B)<\eta\}=0.
\end{equation}
\end{lemma}
\begin{proof}
Assume $H\ne\varnothing$. On $H$ the weak and weak-star topologies coincide, and by separability of $C(\D)$ they are metrizable. Choose a weakly dense sequence $(\nu_j)$ in $H$ and let $m$ be the fair-coin probability measure on $\D$. Normalize
\[
 m+\sum_{j=1}^{\infty}2^{-j}\frac{|\nu_j|}{1+\norm{\nu_j}}
\]
to obtain $\lambda_0$. The measures absolutely continuous with respect to $\lambda_0$ form a closed subspace of $\M(\D)$ isometric to $L_1(\lambda_0)$. This subspace is weakly closed and contains every $\nu_j$, hence $H$. The Dunford--Pettis criterion in $L_1(\lambda_0)$ gives \eqref{uniformac}.
\end{proof}

\subsection*{The upper estimate}
The ideal property gives
\begin{equation}\label{ideal}
\wn{ASB}\leq\norm{A}\wn{S}\norm{B}
\end{equation}
for composable bounded operators $A,S,B$.

Let $T:C(K)\to C(L)$ be bounded, with $K,L$ nonempty (otherwise $T=0$). With $J,P$ as above, set $S=TP:C(\D)\to C(L)$. Since $T=SJ$, applying \eqref{ideal} to these identities and their adjoints gives
\begin{equation}\label{reduction}
\wn{S}=\wn{T},\qquad \wn{S^*}=\wn{T^*}.
\end{equation}
Fix $\varepsilon>0$ and let $d=\wn{S^*}$. Choose a weakly compact operator $A:\M(L)\to\M(\D)$ with $\norm{S^*-A}<d+\varepsilon$. The weak closure $H$ of $A(B_{\M(L)})$ is weakly compact. Let $\lambda_0$ be the probability measure of Lemma~\ref{control} for $H$.

To remove the atoms of the control measure, let $m$ be the fair-coin probability measure and consider the contractions
\[
\begin{aligned}
 I:C(\D)&\longrightarrow C(\D\times\D),& (If)(x,y)&=f(x),\\
 Q:C(\D\times\D)&\longrightarrow C(\D),& (Qh)(x)&=\int_\D h(x,y)\,dm(y).
\end{aligned}
\]
Since $QI=I_{C(\D)}$, the operator $U=SQ$ satisfies
\begin{equation}\label{secondreduction}
\wn{U}=\wn{S},\qquad \wn{U^*}=\wn{S^*}=d,
\end{equation}
again by \eqref{ideal}. The operator $A_1=Q^*A$ is weakly compact and $\norm{U^*-A_1}<d+\varepsilon$.

The probability measure $\lambda=\lambda_0\otimes m$ has full support and is nonatomic. By Fubini, $Q^*\nu=\nu\otimes m$ for $\nu\in\M(\D)$. Consequently $Q^*(H)$ is weakly compact in the closed subspace $L_1(\lambda)$ of $\M(\D\times\D)$. The Dunford--Pettis criterion supplies $\eta>0$ such that
\begin{equation}\label{dpbound}
\sup_{t\in L}|A_1\delta_t|(B)<\varepsilon
\quad\text{whenever $B$ is Borel and $\lambda(B)<\eta$.}
\end{equation}
The family $\mu_t=U^*\delta_t$ is bounded and weak-star continuous, since $\mu_t(h)=(Uh)(t)$. For such $B$,
\[
|\mu_t|(B)\leq\norm{U^*-A_1}+|A_1\delta_t|(B)<d+2\varepsilon.
\]
The Cantor space is homeomorphic to $\D\times\D$. Apply Lemma~\ref{truncation}, transporting the measures through this homeomorphism, with $a=d+2\varepsilon$. There is a weak-star continuous family $\rho_t=g_t\lambda$ with $\sup_t\norm{g_t}_\infty<\infty$ and
\begin{equation}\label{operatorerror}
\sup_{t\in L}\norm{U^*\delta_t-\rho_t}\leq2d+4\varepsilon.
\end{equation}

Define $W:C(\D\times\D)\to C(L)$ by $(Wh)(t)=\int h g_t\,d\lambda$. Since $(\rho_t)$ is weak-star continuous, $Wh\in C(L)$. Moreover,
\[
\norm{Wh}_\infty\leq\bigl(\sup_t\norm{g_t}_\infty\bigr)\norm{h}_{L_2(\lambda)}.
\]
Thus $W$ factors through $L_2(\lambda)$ and is weakly compact. From \eqref{operatorerror},
\[
\wn{U}\leq\norm{U-W}=\sup_{t\in L}\norm{U^*\delta_t-\rho_t}
\leq2d+4\varepsilon.
\]
By \eqref{reduction} and \eqref{secondreduction}, letting $\varepsilon\downarrow0$ gives $\wn{T}\leq2\wn{T^*}$.

\subsection*{Optimality of the factor \texorpdfstring{$2$}{2}}
Let $(s_n)$ and $(t_n)$ be sequences of distinct points converging to $s_0\in K$ and $t_0\in L$, respectively, with no term equal to its limit. Choose $h_n\in C(L)$ with pairwise disjoint supports, $0\leq h_n\leq1$ and $h_n(t_n)=1$. Indeed, by regularity one may successively choose neighborhoods of $t_n$ with closures disjoint from the other points of the convergent sequence and the preceding closures, and then apply Urysohn's lemma.

Define $T:C(K)\to C(L)$ by
\begin{equation}\label{extremizer}
 (Tf)(t)=\sum_{n=1}^{\infty}(-1)^nh_n(t)\big(f(s_n)-f(s_0)\big).
\end{equation}
Since the supports are disjoint and $f(s_n)\to f(s_0)$, the series converges uniformly for each $f$. Moreover, $\norm{T}\leq2$ and
\[
T^*\delta_{t_n}=(-1)^n(\delta_{s_n}-\delta_{s_0}),
\]
so $\norm{T}=2$.

For a weakly compact operator $W:C(K)\to C(L)$, put $\omega_n=W^*\delta_{t_n}$ and $\omega_0=W^*\delta_{t_0}$. The sequence $(\omega_n)$ converges weak-star to $\omega_0$; it also converges weakly, since the two topologies coincide on the weakly compact closure of $W^*(B_{\M(L)})$. For $D_0=\{s_0,s_1,\ldots\}$, the map
\[
 P_0:\M(K)\to\ell_1(D_0),\qquad P_0\nu=(\nu(\{s\}))_{s\in D_0},
\]
is a contraction by the definition of total variation. The Schur property gives $P_0\omega_n\to P_0\omega_0$ in norm. In particular,
\[
\omega_n(\{s_0\})\to a:=\omega_0(\{s_0\}),\qquad \omega_n(\{s_n\})\to0.
\]
Evaluating the variation of $(T^*-W^*)\delta_{t_n}$ on the two disjoint singletons, we obtain
\[
\norm{T-W}\geq |(-1)^n-\omega_n(\{s_n\})|+|-(-1)^n-\omega_n(\{s_0\})|.
\]
Passing to the even and odd subsequences yields
\[
\norm{T-W}\geq1+\max\{|1-a|,|-1-a|\}\geq2.
\]
Thus $\wn{T}=2$.

To estimate the adjoint, let $u=\sum_{n\geq1}(-1)^nh_n$, a bounded Borel function with $|u|\leq1$, and put $c_n(\nu)=(-1)^n\int h_n\,d\nu$ for $\nu\in\M(L)$. Disjointness of the supports gives
\[
\sum_{n\geq1}|c_n(\nu)|\leq\int\sum_{n\geq1}h_n\,d|\nu|\leq\norm{\nu}.
\]
Integrating \eqref{extremizer} and using dominated convergence for $u$, we obtain
\[
T^*\nu=\sum_{n\geq1}c_n(\nu)\delta_{s_n}-\left(\int u\,d\nu\right)\delta_{s_0}.
\]
The operator $R:\M(L)\to\M(K)$ given by $R\nu=-(\int u\,d\nu)\delta_{s_0}$ has rank one and satisfies $\norm{T^*-R}\leq1$. Hence $\wn{T^*}\leq1$. The upper estimate already proved gives $2=\wn{T}\leq2\wn{T^*}$, so $\wn{T^*}=1$. \qed

\section{Proof of Corollary~\ref{calkin}}
Let $\mathcal A=\B(C(K))/\W(C(K))$, with $\norm{[T]}_w=\wn{T}$. By Gantmacher's theorem and the ideal property, $p([T])=\wn{T^*}$ is an algebra norm on $\mathcal A$ (the adjoint reverses multiplication). Since $K$ is sequentially compact, \cite[Corollary 1.9]{AN} asserts that $p$ is minimal. Theorem~\ref{main} gives
\[
p([T])\leq\norm{[T]}_w\leq2p([T]),
\]
so the weak essential norm is minimal as well. The operator constructed above with $L=K$ satisfies $p([T])=1<2=\norm{[T]}_w$; hence the weak essential norm fails Bonsall's minimality property. \qed

\section{A characterization in terms of the representing measures}

For a bounded subset $H$ of a Banach space $E$, let $\omega(H)$ denote its measure of weak noncompactness introduced by De Blasi \cite{DeBlasi}, namely the infimum of those $\varepsilon>0$ for which $H\subset D+\varepsilon B_E$ for some weakly compact set $D\subset E$. For relations between $\omega$ and other measures of weak noncompactness in connection with the Schur property, see \cite{Kalenda}. Quantitative forms of the Dunford--Pettis property and its reciprocal appear in \cite{KKS,KS}, and of Pe{\l}czy\'nski's property (V) in \cite{Krulisova}. The factorization formula of Acuaviva and Nasseri gives an exact expression for the dual weak essential norm in terms of $\omega$.

\begin{corollary}\label{deblasi}
Let $K,L$ be nonempty compact Hausdorff spaces and let $T:C(K)\to C(L)$ be bounded. Then
\[
\wn{T^*}=\omega(\{T^*\delta_t:t\in L\}).
\]
If $K$ is metrizable, then $\wn{T}\leq2\omega(\{T^*\delta_t:t\in L\})$. The factor $2$ is optimal for every such pair with $K$ infinite and $L$ containing a nontrivial convergent sequence.
\end{corollary}
\begin{proof}
Write $H=\{T^*\delta_t:t\in L\}$. For every weakly compact $A:\M(L)\to\M(K)$ we have $H\subset\overline{A(B_{\M(L)})}^{\,w}+\norm{T^*-A}B_{\M(K)}$. Thus $\omega(H)\leq\wn{T^*}$.

For the converse, fix $\varepsilon>\omega(H)$ and a weakly compact set $D\subset\M(K)$ with $H\subset D+\varepsilon B_{\M(K)}$. If $V:c_0\to C(K)$ is a contraction, then $V^*(D)$ is weakly compact in $\ell_1$ and hence norm compact by the Schur property and the Eberlein--\v{S}mulian theorem. In particular, its coordinates converge to zero uniformly. Writing $(e_n)$ for the unit vector basis of $c_0$, we get
\[
\norm{TVe_n}_\infty\leq\sup_{\nu\in D}|(V^*\nu)_n|+\varepsilon.
\]
Consequently $m(TV)\leq\varepsilon$, where $m(S)=\inf_{\norm{x}=1}\norm{Sx}$ is the minimum modulus. Acuaviva and Nasseri's formula \cite[Theorem 1.5]{AN},
\[
\wn{T^*}=\sup\{m(TV):V:c_0\to C(K),\ \norm{V}\leq1\},
\]
now gives $\wn{T^*}\leq\varepsilon$. Letting $\varepsilon$ decrease to $\omega(H)$ proves the identity. The other assertions follow from Theorem~\ref{main}.
\end{proof}

\section*{Declarations}
\noindent\textbf{Data availability.} No datasets were generated or analysed in this theoretical study.

\end{document}